\documentclass[12pt]{amsart}
\usepackage[left=2.8cm,right=2.8cm,top=2.5cm,bottom=2.5cm]{geometry}
\usepackage[T1]{fontenc}
\usepackage{amsmath,amssymb,amsthm}
\usepackage{mathptmx,helvet,courier}
\usepackage{mathrsfs}
\usepackage{xcolor}
\usepackage[colorlinks=true,citecolor=red,linkcolor=blue]{hyperref}
\usepackage{bookmark}

\DeclareMathAlphabet{\mathcal}{OMS}{cmsy}{m}{n}
\DeclareSymbolFont{largesymbols}{OMX}{cmex}{m}{n}

\newtheorem{theorem}{Theorem}[section]

\newtheorem{lemma}[theorem]{Lemma}

\newtheorem{corollary}[theorem]{Corollary}
\newtheorem*{definition*}{Definition}

\newtheorem*{observation*}{Observation}

\newtheorem*{assumption*}{Assumption}
\newtheorem*{question*}{Question}
\newtheorem*{conjecture*}{Conjecture}

\theoremstyle{definition}

\theoremstyle{remark}
\newtheorem{remark}{Remark}[section]
\newtheorem*{remark*}{Remark}

\numberwithin{equation}{section}

\newcommand{\D}{\mathbb{D}}

\newcommand{\E}{\mathbb{E}}
\newcommand{\T}{\mathbb{T}}

\newcommand{\B}{\mathcal{B}}

\newcommand{\sgn}{\mathrm{sgn}}

\newcommand{\dd}{\mathrm{d}}

\newcommand{\one}{\mathbf{1}}

\renewcommand{\thefootnote}{\alph{footnote}}

\newcommand{\astfootnote}[1]{%
\let\oldthefootnote=\thefootnote%
\setcounter{footnote}{0}%
\renewcommand{\thefootnote}{\fnsymbol{footnote}}%
\footnote{#1}%
\let\thefootnote=\oldthefootnote%

}

\begin{document}

\title[The Bloch-Carleson measure]{Carleson measures for the Bloch space}

\author{Guanlong BAO}
\address{Guanlong Bao: Department of Mathematics, Shantou University, Shantou, Guangdong, 515821, China}
\email{glbao@stu.edu.cn}

\author{Fangmei Sun}
\address{Fangmei SUN: School of Mathematics and Systems Science, Guangdong Polytechnic Normal University, Guangzhou, 510665, China}
\email{fmsun@foxmail.com}

\author{Zipeng Wang}
\address{Zipeng WANG: College of Mathematics and Statistics, Chongqing University, Chongqing
401331, China}
\email{zipengwang2012@gmail.com}

\begin{abstract}
For $0<p<\infty$, a complete intrinsic  characterization of   $p$-Carleson measures for the Bloch space   is  obtained. This  characterization is formulated in terms of   Girela-Pel\'aez-P\'erez-Gonz\'alez-R\"atty\"a's logarithmic moment condition and a Carleson-type geometric condition. We also show that the $p$-Carleson measure for the Bloch space  and its vanishing counterpart coincide. 
\end{abstract}


\maketitle




 \section{Introduction and main results}
Let $\mu$ be a finite positive Borel  measure on the open unit disk $\mathbb{D}$ and $0<p<\infty$. Let $H^p$ be the classical Hardy space and $L^p(\mathbb{D}, \mu)$ be the  Lebesgue  space on $\D$.
Starting with Carleson's fundamental work on interpolation and the Corona problem for the space of bounded analytic functions on $\D$ (cf. \cite{Car1, Car2}), Carleson measures
play a central role in many areas of analysis, geometry, and related fields.
 Carleson's remarkable result gave  that the bounded embedding  of  $H^p$ into  $L^p(\mathbb{D},\mu)$ is determined by the growth of the measure on Carleson squares near the boundary of $\D$. This is known as Carleson's geometrical characterization in the literature, and obtaining such Carleson-type characterization is an important topic  on the study of various function spaces.

 In this paper, we study Carleson measures for  the Bloch space $\mathcal{B}$. Recall that the Bloch space $\mathcal{B}$ consists of the analytic function $f$ on $\mathbb{D}$ such that
 \[
 \|f\|_{\mathcal{B}}=|f(0)|+\sup_{z\in\mathbb{D}}(1-|z|^2)|f'(z)|<\infty.
 \]
 The Bloch space is a  classical analytic function space and has rich theory;  see \cite{Zhu}. However, the  intrinsic, simple, and complete  characterization of Carleson measures for $\mathcal{B}$ is not clear before.

Let $0<p<\infty$. A positive Borel  measure $\mu$ on $\D$ is called a $p$-Carleson measure for $\mathcal{B}$ if  the natural embedding $J_\mu:\mathcal{B}\to L^p(\D, \mu)$ is bounded. In other words,  there is a constant $C>0$ such that
\begin{equation}\label{eq:embedding}
 \bigg(\int_{\mathbb{D}}|f(z)|^pd\mu(z)\bigg)^{\frac{1}{p}}\le C \|f\|_{\mathcal{B}}
\end{equation}
 for all $f\in\mathcal{B}$.
We denote $C_p(\mu)$ by the operator norm of $J_\mu$. If the embedding operator  $J_\mu:\mathcal{B}\to L^p(\D, \mu)$ is compact, then $\mu$ is said to be a vanishing 
$p$-Carleson measure for $\mathcal{B}$. 

From  \cite[Theorem~4]{DRWW}, \cite[Theorem~1.7]{GPPR}, and \cite[Theorem 1.3]{YY}, it is known that  $p$-Carleson measures for $\mathcal{B}$  played a key role in the study of certain Toeplitz operators and small
Hankel operators  related to Bergman spaces.

In their systematic work on $p$-Carleson measures for $\B$, Girela, Pel\'aez,
P\'erez-Gonz\'alez and R\"atty\"a \cite[Theorem~1.1]{GPPR} introduced  logarithmic moment conditions to characterize  $p$-Carleson measures for  $\B$. More precisely, for every $0<p<\infty$, the necessary condition of  $p$-Carleson measure for $\B$ is
\begin{equation}\label{eq:necessary}
 \int_{\mathbb{D}}\left(\log\frac{e}{1-|z|}\right)^{p/2}\,\dd\mu(z)<\infty
\end{equation}
and the condition
\begin{equation}\label{eq:sufficient}
 \int_{\mathbb{D}}\left(\log\frac{e}{1-|z|}\right)^p d\mu(z)<\infty
\end{equation}
is sufficient for the bounded embedding \eqref{eq:embedding}. For the radial measure which means that the measure is rotation invariant, the condition \eqref{eq:necessary} is also
sufficient \cite[Corollary~1.1]{GPPR}.

Another approach to the  $p$-Carleson measure problem for $\B$ comes from a Littlewood-Paley
deformations of  nonradial weighted Dirichlet spaces induced by  certain variants of the Green potential. Indeed, 
Bao,  Du, Wulan and Zhu \cite[Theorem~3.1 and Corollary~3.2]{BDWZ} obtained an equivalent characterization of $p$-Carleson measures  for $\B$  by the potentials introduced in \cite{BGP}. The celebrated work of Arcozzi, Rochberg and Sawyer
\cite{ARS} provided a Carleson-type geometric characterization of Carleson measures for analytic Besov spaces.

In the recent survey \cite[p.~2336, Question~1]{Bao}, the first  author of current paper collected the folk problem on whether one could characterize $p$-Carleson measures  for $\B$   by some  geometric condition on Carleson squares. An important advance in this direction is due to Hu and Zhou \cite[Theorems~1.4 and~1.6]{HZ}. By introducing  a capacity related to dyadic Carleson tents, they obtain equivalent descriptions  of the  boundedness and the  compactness of the  embedding $J_\mu:\mathcal{B}\to L^p(\D, \mu)$, respectively.  In fact, it is difficult to check whether the capacity condition holds even for a given radial  measure $\mu$, and from capacity conditions it is also not clear whether the boundedness and the compactness of the operator  $J_\mu:\mathcal{B}\to L^p(\D, \mu)$ coincide.

The main motivation of current work is to understand the roles of Girela, Pel\'aez,
P\'erez-Gonz\'alez and R\"atty\"a's logarithmic moment conditions and Carleson's geometric characterization of  $p$-Carleson measures for $\B$. We find that the $p$-Carleson measures for $\B$ can be characterized by combining these two types of conditions.

To state our result, let $\mathbb{T}$ be the unit circle with normalized arc length which is clearly identified with the interval $[0,1]$.  For any arc $I\subset\mathbb{T}$, let
$$
 Q_I=\{z\in\mathbb{D}:z/|z|\in I,\ 1-|I|\le |z|<1\}
$$
be the Carleson square associated to $I$ where $|I|$ is the normalized arc length of $I$. Moreover, by its middle point, we divide the interval $I$ into two subintervals $I_-$ and $I_+$. If $\mu(Q_I)>0$,
set
$$
 b_\mu(I)=(\mu(Q_{I_-})-\mu(Q_{I_+}))/(\mu(Q_I)),
$$
and $b_\mu(I)=0$ otherwise.

Let $\mathcal{G}$ be the standard dyadic system on $\mathbb{T}$ given by
\[
 \mathcal{G}=\{[j2^{-n},(j+1)2^{-n}): n\in\mathbb{N}, j=0,\ldots,2^n-1\},
\]
where $\mathbb{N}$ is the set of nonnegative natural integers.
For $t\in\mathbb{T}$, let $\mathcal{G}^t=\{I+t:I\in\mathcal{G}\}$ be the shifted dyadic
system. For each $z\in\mathbb{D}$, define
\begin{equation}\label{eq:imbalance}
 B_\mu(z)=\int_{\mathbb{T}}\sum_{\substack{I\in\mathcal{G}^t: z\in Q_I}}
             |b_\mu(I)| dt.
\end{equation}

Now, we state our result as follows:
\begin{theorem}\label{thm:main}
Let $0<p<\infty$ and let $\mu$ be a finite positive Borel measure
on $\D$. Then the measure $\mu$ is a $p$-Carleson measure  for $\B$ if and only if
\eqref{eq:necessary} holds and $B_\mu\in L^p(\D, \mu)$. Moreover,
\begin{equation}\label{eq:main}
 C_p(\mu)^p\asymp_p
 \int_{\D}\left[
    \left(\log\frac{e}{1-|z|}\right)^{p/2}+B_\mu(z)^p
 \right]d\mu(z).
\end{equation}
The constants of comparison depend only on $p$.
\end{theorem}

\begin{remark}
The estimate \eqref{eq:main} recovers the logarithmic moment
conditions of Girela, Pel\'aez, P\'erez-Gonz\'alez and R\"atty\"a
\cite{GPPR}. The necessity of \eqref{eq:necessary} follows directly
from the first term. To see the sufficiency of \eqref{eq:sufficient},
observe that, for each $t$, exactly one square of level $n$ contains
$z$ if $2^{-n}\ge1-|z|$, and none does otherwise. Since
$|b_\mu(I)|\le1$, we have
\begin{equation}\label{eq:count}
 0\le B_\mu(z)\le\sum_{\substack{n\ge0\\2^{-n}\ge1-|z|}}1
 \asymp\log\frac{e}{1-|z|}.
\end{equation}
\end{remark}

\begin{remark}
If $\mu$ is rotation invariant, then $\mu(Q_{I_-})=\mu(Q_{I_+})$
for every arc $I$. Thus $B_\mu$ vanishes identically and
\eqref{eq:main} reduces to
\[
 C_p(\mu)^p\asymp_p
 \int_{\D}\left(\log\frac{e}{1-|z|}\right)^{p/2}\dd\mu(z).
\]
This gives the quantitative form of the radial criterion in
\cite[Corollary~1.1]{GPPR}.
\end{remark}

The discrete measures serve as toy models in the work of Girela, Pel\'aez, P\'erez-Gonz\'alez. By Theorem~\ref{thm:main}, we have the following corollary.
\begin{corollary}\label{cor:discrete}
Suppose the   sequence $(z_j)\subset\D$ satisfies $\sum_j(1-|z_j|)^\sigma<\infty$ for some $0<\sigma<1$. 
For a positive number sequence $(a_j)$, let $\mu=\sum_j a_j\delta_{z_j}$. Then $\mu$ is a $p$-Carleson measures for $\B$ if and only if
$
 \sum_j a_j L(z_j)^p<\infty,
$
where $L(z)=\log(e/(1-|z|))$.
\end{corollary}

\begin{remark}
By further applications of Corollary \eqref{cor:discrete}, we can recover \cite[Theorem~1.5, Corollary~1.2, Proposition~5.1 and Theorem~5.1]{GPPR}. See more details in Subsection \eqref{sec:proof-of-corollary}.
\end{remark}

For $z\in\D$ and $r>0$, let $D(z,r)=\{w\in\D:|w-z|<r\}$ be a Euclidean disk on the unit disk. A positive Borel measure $\mu$ on  $\D$  is said to be a doubling measure on $\D$ if there is a constant $K>0$ such that $\mu(D(z,2r))\le K\mu(D(z,r))$ for every $z\in\D$ and $r>0$.

\begin{corollary}\label{cor:doubling}
For $0<p<\infty$, 
all  doubling measures on $\D$ are  $p$-Carleson measures for $\B$. 
\end{corollary}

During our study of Bloch-Carleson measures, we found that the classes of
 $p$-Carleson measures for $\B$ and the vanishing ones coincide for every $0<p<\infty$. This fact may already be known, but we have not found a reference in the literature. For completeness, we state the result as follows.

\begin{theorem}\label{thm:compact}
Let $0<p<\infty$ and let $\mu$ be a finite positive Borel measure on
$\D$. The embedding $J_\mu:\mathcal{B} \to L^p(\mu)$ is bounded if and
only if it is compact.
\end{theorem}

The proof of Theorem~\ref{thm:main} uses Makarov's approximation
of Bloch functions by dyadic martingales with bounded increments
\cite{Mak}. The logarithmic moment of order $p/2$ controls the centered
sum. For the reverse estimate, the key step is to approximate
the average of the signed dyadic sums, up to a bounded error, by
the real part of a single Bloch function.
The proof of Theorem~\ref{thm:compact} uses some disjoint annuli and the Khintchine's inequality.

Starting from the next section, we are going to prove the main theorems and its
corollaries.

\section{The proofs}
\subsection{Some lemmas}
We start with Makarov's classical approximation of Bloch functions by dyadic martingales (see \cite[Sections~1.B and~2.A]{Mak} and \cite[Section~5]{DLP}). We include a brief proof to make explicit the dependence
of the coefficients on the translation parameter $t$.
For any arc $I$, let $Q_I$ be its associated Carleson square and $T_I=Q_I\setminus(Q_{I_-}\cup Q_{I_+})$ be the upper half of $Q_I$.
We further define a function $X_I$ on $\mathbb{D}$ by letting $$X_I=\one_{Q_{I_-}}-\one_{Q_{I_+}}.$$

\begin{lemma}\label{lem:analysis}
Let $f\in\mathcal{B}$ with $\|f\|_{\mathcal{B}}\le1$. Then there is an absolute constant $C$ such that for any $t\in\mathbb{T}$ we can find $\{a_I^t: I\in\mathcal{G}^t\}$ with $|a_I^t|\le C$ and
\begin{equation}\label{eq:analysis}
 |f(z)-f(0)-\sum_{I\in\mathcal{G}^t}a_I^t X_I(z)|\le C,
 \qquad \forall z\in\mathbb{D}.
\end{equation}
\end{lemma}
\begin{proof}
Take $f\in\mathcal{B}$ with $\|f\|_{\mathcal{B}}\le1$. For an left-closed and right open interval $I\in\mathcal{G}^t$, we may write $I=[u,v)$ since $\mathbb{T}$ is identified with $[0,1]$. For any $0\leq s<1$, set
\[
 A_I(s)=\frac1{|I|}\int_u^v f(se^{2\pi i y}) dy.
\]
Then we claim that $\lim_{s\to1}A_I(s)$ exists. Let $F_I=\lim_{s \to 1}A_I(s)$. There is a constant $C>0$ such that
\begin{equation}\label{eq:arc}
 |F_I-f(z)|\le C,\qquad z\in\overline{T_I}.
\end{equation}
Let $s_0=1-|I|/2\geq 1/2$ and consider the arc $\{s_0e^{2\pi i x}:u\le x\le v\}\subset\mathbb{D}$. Since $|f'(z)|\le(1-|z|^2)^{-1}$ for any $z\in\mathbb{D}$, for $1-|I|\le r\le s_0$,
\[
 |f(re^{2\pi i x})-f(s_0e^{2\pi i x})|
 \le\int_r^{s_0}\frac{d s}{1-s^2}
 \le\log\frac{1-r}{1-s_0}\le\log 2.
\]
It follows that $|A_I(s_0)-f(z)|\lesssim1$ on $\overline{T_I}$. On the other hand, for any $s_0\leq s<1$, by direct computations,
$
 A_I'(s)=\frac{f(se^{2\pi i v})-f(se^{2\pi i u})}{2\pi i s|I|}.
$
Moreover, $
 |A_I'(s)|\lesssim\frac1{|I|}(1+\log\frac{1-s_0}{1-s}).
$
Hence, the limit $F_I$ exists and $|F_I-A_I(s_0)|\lesssim1$, which proves \eqref{eq:arc}. Furthermore, by the mean value property and additivity of the integral, we get
$F_{\T}=f(0)$ and $F_I=\frac{F_{I_-}+F_{I_+}}2$.
Take
\[
 a_I^t=\frac{F_{I_-}-F_{I_+}}2
      =F_{I_-}-F_I=F_I-F_{I_+}.
\]
If $J\in\{I_-,I_+\}$, by \eqref{eq:arc}, $|a_I^t|=|F_J-F_I|\lesssim1$. For fixed $I\in\mathcal{G}$ and $s<1$, $A_{I+t}(s)$ is continuous as a function of $t$. Hence, by taking limits, the function $a_{I+t}^t$ is measurable.

Now fix $z$ and $t$, let $k\ge0$ be the unique integer such that
$
 2^{-k-1}<1-|z|\le 2^{-k}.
$
Then, the arcs $I\in\mathcal{G}^t$ with $z\in Q_I$ form a chain $I_0\supset I_1\supset\cdots\supset I_k$.
Observe $a_{I_j}^t X_{I_j}(z)=F_{I_{j+1}}-F_{I_j}$ for $j<k$ and $X_{I_k}(z)=0$, we get
\[
 \sum_{I\in\mathcal{G}^t}a_I^t X_I(z)
 =\sum_{j=0}^{k-1}(F_{I_{j+1}}-F_{I_j})
 =F_{I_k}-f(0).
\]
The sum is empty when $k=0$. Now \eqref{eq:analysis} follows
from \eqref{eq:arc} applied to $z\in T_{I_k}$. This completes the whole proof.
\end{proof}

By homogeneity of the coefficients $a_I^t$ in Lemma~\ref{lem:analysis}, we now assume that $|a_I^t|\leq 1$. For any $m\geq 0$,
set
\begin{equation}\label{eq:mart}
 M_m^t=\sum_{\substack{I\in\mathcal{G}^t: |I|>2^{-m}}}
 a_I^t (X_I-b_\mu(I)\one_{Q_I}).
\end{equation}

For fixed $t$, let $\mathcal F_m$ be the $\sigma$-algebra generated
by
$
 \{Q_I:I\in\mathcal{G}^t, |I|=2^{-m}\}
 \cup
 \{T_J:J\in\mathcal{G}^t, |J|>2^{-m}\}.
$ It is easy to see that $(\mathcal F_m)_{m\ge0}$ is a filtration. Each $M_m^t$ is bounded and $\mathcal F_m$-measurable, and $M_0^t=0$. Moreover,
\[
 \mathbb{E}_\mu(M_{m+1}^t\mid\mathcal F_m)=M_m^t,\qquad m\ge0.
\]
Thus $(M_m^t)_{m\geq 0}$ is a martingale with respect to the filtration $(\mathcal F_m)_{m\ge0}$. For instance, the martingale limit can be described pointwise. For $z\in\mathbb{D}$ with $
 2^{-k-1}<1-|z|\le 2^{-k},
$
we have, for every $m\ge k+1$,
\[
 M_m^t(z)=M_{k+1}^t(z)
 =\sum_{j=0}^{k-1}a_{I_j}^t\bigl(X_{I_j}(z)-b_\mu(I_j)\bigr)
   -a_{I_k}^t b_\mu(I_k).
\]
For every $t$ we have
\[
 M_\infty^t(z):=\lim_{m\to\infty}M_m^t(z)=M_{k+1}^t(z),\qquad
 \sup_{m\ge0}|M_m^t(z)|\le 2(k+1)\lesssim\log\frac{e}{1-|z|}.
\]
For $I\in\mathcal{G}$, the function $(t,z)\mapsto\one_{Q_{I+t}}(z)$ is
Borel measurable. Integration in $z$ gives the measurability of
$t\mapsto\mu(Q_{I+t})$ and hence of $t\mapsto b_\mu(I+t)$.
It follows that $M_m^t(z)$ and its pointwise limit are jointly
measurable in $(t,z)$.

Next, we write
\begin{equation}\label{eq:decomposition}
 \sum_{I\in\mathcal{G}^t} a_I^t X_I(z)
 =M_\infty^t(z)+\sum_{\substack{I\in\mathcal{G}^t:z\in Q_I}}a_I^t b_\mu(I).
\end{equation}
By the Carleson-type condition \eqref{eq:imbalance}, the second term will be controlled by
$B_\mu(z)$. We now estimate the first one.

\begin{lemma}\label{lem:mart}
For $0<p<\infty$, uniformly over the coefficients in \eqref{eq:mart},
\begin{equation}\label{eq:martbound}
 \int_{\D}\left(\int_{\T}|M_\infty^t(z)|\dd t\right)^p\dd\mu(z)
 \lesssim_p \int_{\D}\left(\log\frac{e}{1-|z|}\right)^{p/2}\dd\mu(z).
\end{equation}
\end{lemma}

\begin{proof}
Fixed $t\in\mathbb{T}$. We set $q=p+3$ and the martingale difference $d_j=M_{j+1}-M_j$ and Doob's maximal operator $M_m^*=\max_{0\le j\le m}|M_j|$. At each level at most one box contains $z$, hence $|d_j(z)|\le2$.
Moreover, $d_j(z)=0$ if $2^{-j}<1-|z|$. By \eqref{eq:count},
\[
 \sum_{j=0}^{m-1}|d_j(z)|^2
 \lesssim\min \{m,\log\frac{e}{1-|z|} \}.
\]
For $j<m$, since $|M_j|+|d_j|\le3M_m^*$, we have
\[
 |M_{j+1}|^q-|M_j|^q
 \le q|M_j|^{q-2}\Re(\overline{M_j}d_j)
       +C_q|d_j|^2(M_m^*)^{q-2},
\]
Recall the linear term has integral zero by $\E_\mu(d_j\mid\mathcal F_j)=0$. Integrating, summing over
$j<m$ and applying H\"older's inequality, we obtain
\begin{align*}
 \|M_m\|_{L^q(\mu)}^q
 &\lesssim_q\int_{\D}\left(\sum_{j=0}^{m-1}|d_j|^2\right)
                      (M_m^*)^{q-2}\dd\mu\\
 &\lesssim_q
 \left(\int_{\D}\min\left\{m,\log\frac{e}{1-|z|}\right\}^{q/2}
            \dd\mu(z)\right)^{2/q}\|M_m^*\|_{L^q(\mu)}^{q-2}.
\end{align*}
Recall Doob's maximal inequality,
$\|M_m^*\|_{L^q(\mu)}\le q(q-1)^{-1}\|M_m\|_{L^q(\mu)}$.
Thus, uniformly in $t$ and $m$,
\begin{equation}\label{eq:highmoment}
 \int_{\D}|M_m^t(z)|^q\dd\mu(z)
 \lesssim_q \int_{\D}\min\left\{m,\log\frac{e}{1-|z|}\right\}^{q/2}
 \dd\mu(z).
\end{equation}
For $\lambda\ge1$, choose $m=\lceil2\lambda^2\rceil$. At every
point where $\log\frac{e}{1-|z|}\le\lambda^2$, we have
\[
 2^{-m}\le e^{-2(\log 2)\lambda^2}< e^{1-\lambda^2}\le1-|z|.
\]
Thus $M_\infty^t(z)=M_m^t(z)$ for all $t$ at such a point.
By Chebyshev's inequality and Jensen's inequality in $t$ with exponent $q$, we obtain
\begin{align*}
 \mu\left\{z:\int_{\T}|M_\infty^t(z)|\dd t>\lambda\right\}
 &\le\mu\left\{z:\log\frac{e}{1-|z|}>\lambda^2\right\}
 +\frac1{\lambda^q}\int_{\T}\int_{\D}|M_m^t(z)|^q\dd\mu(z)\dd t\\
 &\le\mu\left\{z:\log\frac{e}{1-|z|}>\lambda^2\right\}
 +\frac{C_q}{\lambda^q}\int_{\D}
 \min\left\{\lambda^2,\log\frac{e}{1-|z|}\right\}^{q/2}\dd\mu(z),
\end{align*}
where the last step uses \eqref{eq:highmoment} and $m\le3\lambda^2$.

We multiply by $p\lambda^{p-1}$ and integrate over $[1,\infty)$.
The first term is controlled by
\[
 \int_{\D}\left[(\log\frac{e}{1-|z|})^{p/2}-1\right]\dd\mu(z).
\]
The second term is estimated by splitting the inner
integral at $\sqrt{s}$. Then we get the desired estimate \eqref{eq:martbound}. The proof is complete now.
\end{proof}

For our proof of the necessary condition, we use the averaging argument over shifted dyadic systems used by Garnett and Jones \cite{GJ} as well as Nicolau and Soler i Gibert \cite{NS}. We need the following technical lemma.

\begin{lemma}\label{lem:synthesis}
Let $c_I^t$, $I\in\mathcal{G}^t$, be real coefficients with $|c_I^t|\le1$. There is a holomorphic function $F$ on $\D$
with $F(0)=0$ and $\|F\|_{\mathcal{B}}\le C$ such that
\begin{equation}\label{eq:synth}
 |\Re F(z)-\int_{\T}\sum_{I\in\mathcal{G}^t}c_I^t X_I(z)\dd t |
 \le C,\qquad z\in\D.
\end{equation}
The constant $C$ is absolute.
\end{lemma}

For quickly completing the proof of Theorem \ref{thm:main}, we first assume that Lemma \ref{lem:synthesis} holds.

\subsection{Proof of Theorem~\ref{thm:main}}\label{sec:proof}
We first prove the upper bound in \eqref{eq:main}. Let
$\|f\|_{\mathcal{B}}\le1$ and take the coefficients $a_I^t$ from
Lemma~\ref{lem:analysis}. Substituting \eqref{eq:decomposition}
into \eqref{eq:analysis} and averaging in $t$, we obtain
\[
 |f(z)|\le |f(0)|+C+\int_{\T}|M_\infty^t(z)|\dd t
       +\int_{\T}\sum_{\substack{I\in\mathcal{G}^t\\ z\in Q_I}}
                        |a_I^t|\,|b_\mu(I)|\dd t.
\]
The last integral is bounded by $C B_\mu(z)$, since the coefficients
are uniformly bounded. To pass to the $p$th power we use
$(a+b+c)^p\lesssim_p a^p+b^p+c^p$ for $a,b,c\ge0$. Applying
Lemma~\ref{lem:mart} by homogeneity and using
$\log\frac{e}{1-|z|}\ge1$, we obtain
\[
 \int_{\D}|f(z)|^p\dd\mu(z)
 \lesssim_p\int_{\D}\left[
 \left(\log\frac{e}{1-|z|}\right)^{p/2}+B_\mu(z)^p
 \right]\dd\mu(z).
\]
Taking the supremum over the unit ball of $\mathcal{B}$, we prove the sufficiency
and the desired upper bound.

Conversely, suppose that $J_\mu$ is bounded. The conclusion
\begin{equation}\label{eq:radial}
 \int_{\D}\left(\log\frac{e}{1-|z|}\right)^{p/2}\dd\mu(z)
 \lesssim_p C_p^p(\mu).
\end{equation}
is due to  Girela, Pel\'aez,
P\'erez-Gonz\'alez and R\"atty\"a \cite[Theorem~1.1]{GPPR}. The new contribution here is to estimate $B_\mu$.
We may choose the coefficients such that every mean in
\eqref{eq:decomposition} is nonnegative. Indeed, take
$c_I^t=\sgn b_\mu(I)$ and use this same family in
\eqref{eq:mart} and Lemma~\ref{lem:synthesis}. Since
$c_I^t b_\mu(I)=|b_\mu(I)|$, averaging \eqref{eq:decomposition}
gives the exact identity
\[
 \int_{\T}\sum_{I\in\mathcal{G}^t}c_I^t X_I(z)\dd t
 =\int_{\T}M_\infty^t(z)\dd t+B_\mu(z).
\]
In particular, the last box in the chain contributes
$|b_\mu(I_k)|$ to the sum defining $B_\mu$ before averaging.
This is canceled by $-|b_\mu(I_k)|$ in the centered sum, as
required by $X_{I_k}(z)=0$. Let $F_\mu$ be the function given by Lemma~\ref{lem:synthesis}.
By \eqref{eq:synth},
\[
 |B_\mu(z)-\Re F_\mu(z)|
 \le C+\int_{\T}|M_\infty^t(z)|\dd t.
\]
Recall $\|F_\mu\|_{\mathcal{B}}\le C$
and Lemma~\ref{lem:mart}, we have
\begin{align*}
 \int_{\D}B_\mu(z)^p\dd\mu(z)
 \lesssim_p\int_{\D}|F_\mu(z)|^p\dd\mu(z)
 +\int_{\D}\left(\log\frac{e}{1-|z|}\right)^{p/2}\dd\mu(z) \lesssim_p C_p^p(\mu).
\end{align*}
This proves necessity and the reverse bound in \eqref{eq:main}.
Now we complete the whole proof up to the proof of Lemma~\ref{lem:synthesis}.

\subsection{The proof of Lemma~\ref{lem:synthesis}}
For $n\ge0$ and $x\in\T$, set
\[
 U_n(x)=\int_{\T}\sum_{\substack{I\in\mathcal{G}^t: |I|=2^{-n}}}
 c_I^t\bigl(\one_{I_-}(x)-\one_{I_+}(x)\bigr)\dd t.
\]
For $z=re^{2\pi i x}$, we have
\begin{equation}\label{eq:partial}
 \int_{\T}\sum_{I\in\mathcal{G}^t}c_I^t X_I(z)\dd t
 =\sum_{\substack{n\ge0:2^{-n-1}\ge1-r}}U_n(x).
\end{equation}
Each $U_n$ is bounded by $1$ and has mean zero. Moreover, let $d$ be the shorter arc distance on $\T$,
then for $x,y\in\T$ and every arc $J$, we have
\begin{equation}\label{eq:osc}
 |U_n(x)-U_n(y)|\lesssim\min\{1,2^n d(x,y)\},\qquad
 \left|\int_J U_n(s)\dd s\right|\le 2^{1-n}.
\end{equation}
Let $P_r$ be the Poisson kernel on $\T$. Set
\[
 u(re^{2\pi i x})=\sum_{n=0}^\infty(P_r*U_n)(x).
\]
By the routine estimate,
\begin{equation}\label{eq:high}
 \|P_r*U_n\|_\infty
 \le 2^{1-n}\|P_r'\|_1\lesssim\frac{2^{-n}}{1-r},
\end{equation}
Using the first estimate in \eqref{eq:osc} and $\min\{1,s\}\le s^{1/2}$ for $s\ge0$, we have
\begin{equation}\label{eq:low}
 \begin{aligned}
 \|P_r*U_n-U_n\|_\infty
 \lesssim 2^{n/2}\int_{\T}
 \frac{(1-r)d(y,0)^{1/2}}{(1-r)^2+d(y,0)^2}\dd y \lesssim (2^n(1-r))^{1/2}.
 \end{aligned}
\end{equation}
Let $h=1-r$. By \eqref{eq:low} and \eqref{eq:high},
\[
 |u(z)-\sum_{\substack{n\ge0\\2^{-n-1}\ge h}}U_n(x) |
 \lesssim
 \sum_{\substack{n\ge0\\2^{-n-1}\ge h}}(2^nh)^{1/2}
 +\sum_{\substack{n\ge0\\2^{-n-1}<h}}\frac{2^{-n}}h
 \lesssim1.
\]
It remains to prove the Bloch estimate. Let $|z-w|\leq h/4$. If $|z|\ge1/2$, write
$w=|w|e^{2\pi i y}$. Then $d(x,y)\lesssim h$, and by \eqref{eq:osc},
\[
 \sum_{\substack{n\ge0\\2^{-n-1}\ge\max\{1-|z|,1-|w|\}}}
       |U_n(x)-U_n(y)|
 \lesssim\sum_{\substack{n\ge0\\2^{-n-1}\ge h}}2^nh\lesssim1.
\]
If $|z|<1/2$, both sums contain at most one term. Since
$\|U_n\|_\infty\le1$ and the uniform approximation, we have
gives $|u(w)-u(z)|\lesssim1$. Using the gradient estimate to $u-u(z)$ on the disk of radius $h/4$ centered
at $z$, we obtain
$
 (1-|z|)|\nabla u(z)|\lesssim1.
$
Let $F$ be the holomorphic function with real part $u$ and $F(0)=0$.
Since $|F'|=|\nabla u|$, we have $\|F\|_{\mathcal{B}}\lesssim1$.
By the approximation above and \eqref{eq:partial}, we get \eqref{eq:synth} and complete the whole proof.

\subsection{Proofs of Corollary \ref{cor:discrete} and \ref{cor:doubling}}\label{sec:proof-of-corollary}

\begin{proof}[Proof of Corollary \ref{cor:discrete}]
We first prove the necessity. Suppose that
$\mu=\sum_j a_j\delta_{z_j}$ is a $p$-Bloch-Carleson measure and that
$
\sum_j(1-|z_j|)^\sigma<\infty
$
for some $0<\sigma<1$. Set $M=\mu(\mathbb D)$ and $N_j=\lfloor\log_2\frac{1}{1-|z_j|} \rfloor.$
We claim that
\begin{equation}\label{eq:atomic-estimate}
a_j\leq 2M(1-|z_j|)\exp\big(B_\mu(z_j)\big).
\end{equation}
Indeed, fix $t\in\mathbb T$ and consider the chain of dyadic arcs
$I_0\supset I_1\supset\cdots\supset I_{N_j}$ with  $I_m\in\mathcal G^t$,
where $|I_m|=2^{-m}$ and $z_j\in Q_{I_m}$ for $0\leq m\leq N_j$. By the definition of $b_\mu$, for $0\leq m<N_j$,
\begin{align*}
\mu(Q_{I_{m+1}})
&\leq\max\big\{\mu(Q_{(I_m)_-}),\mu(Q_{(I_m)_+})\big\}\\
&=\frac12\bigg(
\mu(Q_{(I_m)_-})+\mu(Q_{(I_m)_+})
+\big|\mu(Q_{(I_m)_-})-\mu(Q_{(I_m)_+})\big|
\bigg)\\
&\leq\frac{1+|b_\mu(I_m)|}{2}\mu(Q_{I_m}).
\end{align*}
Using the elementary $1+x\leq e^x$, we obtain
\begin{align*}
a_j
\leq\mu(Q_{I_{N_j}})\leq M2^{-N_j}
\prod_{m=0}^{N_j-1}\big(1+|b_\mu(I_m)|\big) \leq M2^{-N_j}
\exp\left(\sum_{m=0}^{N_j-1}|b_\mu(I_m)|\right).
\end{align*}
Taking logarithms and then averaging over $t\in\mathbb T$,
we deduce that
\begin{align*}
\log\frac{a_j}{M} \leq-N_j\log 2+
\int_{\mathbb T}
\sum_{m=0}^{N_j-1}|b_\mu(I_m)| dt \leq-N_j\log 2+B_\mu(z_j).
\end{align*}
Hence,
$
a_j\leq M2^{-N_j}\exp\big(B_\mu(z_j)\big).
$
Since $2^{-N_j}\leq 2(1-|z_j|)$, we verify the claim \eqref{eq:atomic-estimate}.
Now choose $\sigma<\tau<1$ and write
$
u_j=\log\frac{1}{1-|z_j|}.
$
We decompose the index set into two subsets
$
\Lambda_1=\{j:B_\mu(z_j)\geq(1-\tau)u_j\} $ and
$
\Lambda_2=\{j:B_\mu(z_j)<(1-\tau)u_j\}.
$
By Theorem~\ref{thm:main}, we have
\[
\int_{\mathbb D}B_\mu(z)^p\,d\mu(z)<\infty.
\]
Hence,
\begin{align*}
\sum_{j\in\Lambda_1}a_j u_j^p
\leq\frac{1}{(1-\tau)^p}
\sum_{j\in\Lambda_1}a_jB_\mu(z_j)^p \leq\frac{1}{(1-\tau)^p}
\int_{\mathbb D}B_\mu(z)^p\,d\mu(z)<\infty.
\end{align*}
On the other hand, for each $j\in\Lambda_2$, it follows from
\eqref{eq:atomic-estimate} that
\begin{align*}
a_j
\leq 2M(1-|z_j|)\exp\big((1-\tau)u_j\big)=2M(1-|z_j|)^\tau.
\end{align*}
Since $\tau>\sigma$, we have $\sup_{0<x\leq1}x^{\tau-\sigma}\left(\log\frac1x\right)^p<\infty.$
Therefore,
\begin{align*}
\sum_{j\in\Lambda_2}a_j u_j^p
\leq 2M\sum_{j\in\Lambda_2}
(1-|z_j|)^\tau
\left(\log\frac{1}{1-|z_j|}\right)^p \lesssim_{p,\sigma,\tau}
M\sum_j(1-|z_j|)^\sigma<\infty.
\end{align*}
Combining the above estimates and using the finiteness of $\mu$,
we have
\begin{align*}
\sum_j a_j\left(\log\frac{e}{1-|z_j|}\right)^p
=\sum_j a_j(1+u_j)^p \lesssim_p M+\sum_j a_j u_j^p<\infty.
\end{align*}
This proves the necessity. Conversely, suppose that
\[
\sum_j a_j\left(\log\frac{e}{1-|z_j|}\right)^p<\infty.
\]
By \eqref{eq:count}, we have for all $z\in\mathbb{D}$,
\[
B_\mu(z)\lesssim\log\frac{e}{1-|z|}.
\]
It follows that
\begin{align*}
\int_{\mathbb D}
\left[
\left(\log\frac{e}{1-|z|}\right)^{p/2}
+B_\mu(z)^p
\right]d\mu(z) \lesssim_p
\sum_j a_j\left(\log\frac{e}{1-|z_j|}\right)^p
<\infty.
\end{align*}
By Theorem~\ref{thm:main}, the measure $\mu$ is a $p$-Bloch-Carleson measure. This completes the proof.
\end{proof}

First, let $z_k=(1-e^{-k})\zeta_k$, where $k\ge1$ and $\zeta_k\in\T$. Since $\sum_{k\ge1}e^{-\sigma k}<\infty$ for every $\sigma>0$, we have $\sum_{k\ge1} a_k\delta_{z_k}$ is $p$-Bloch-Carleson if and only if $\sum_{k\ge1}a_k k^p<\infty$.
Thus $\sum_k a_k k^{p/2}<\infty$ and $\sum_k a_k k^p=\infty$ give a measure satisfying the necessary moment condition of order $p/2$ such that the embedding fails. Setting $\zeta_k=1$, we recover \cite[Theorem~1.5 and Corollary~1.2]{GPPR}.

Next fix $\eta>1$. For $k\ge0$ and $0\le j<2^k$, set
$z_{k,j}=(1-2^{-\eta k})\zeta_{k,j}$ where $\zeta_{k,j}\in\T$ and $A_k=\sum_{j=0}^{2^k-1}a_{k,j}$.
For $1/\eta<\sigma<1$, we have
$\sum_{k,j}(1-|z_{k,j}|)^\sigma=\sum_{k\ge0}2^{-(\eta\sigma-1)k}<\infty$.
Since $L(z_{k,j})=1+\eta k\log 2$, it follows that $\sum_{k,j}a_{k,j}\delta_{z_{k,j}}$ is $p${-Bloch-Carleson}
if and only if $\sum_{k\ge0}(1+k)^p A_k<\infty$. For $\zeta_{k,j}=\exp(2\pi i j/2^k)$ every point of $\T$ is an accumulation
point, since the angular mesh and the distance to $\T$ both tend to zero.
This yields \cite[Proposition~5.1 and Theorem~5.1]{GPPR}.

Recall that a positive Borel measure $\mu$ on $\mathbb D$ is said
to be doubling if there exists a constant $K\geq 1$ such that
$\mu(D(z,2r))\leq K\mu(D(z,r))$ for all $z\in\mathbb D$ and $r>0$.

\begin{proof}[Proof of Corollary \ref{cor:doubling}]
It is known that any doubling measure $\mu$ on $\mathbb{D}$ satisfies the reverse doubling condition
\begin{equation}\label{eq:reverse-doubling}
\mu(T_I)\geq c\mu(Q_I),\qquad I\in\mathcal G,
\end{equation}
where $c\in(0,1)$ depends only on $K$. We next show that, for every $p>0$,
\begin{equation}\label{eq:doubling-moment}
\int_{\mathbb D}
\left(\log\frac{e}{1-|z|}\right)^p d\mu(z)\lesssim_{p,K}\mu(\mathbb D).
\end{equation}
To this end, for each $n\geq0$, set
$
E_n=\{z\in\mathbb D:1-|z|\leq 2^{-n}\}.
$
It follows from \eqref{eq:reverse-doubling} that
\begin{align*}
\mu(Q_{I_-})+\mu(Q_{I_+})
=\mu(Q_I)-\mu(T_I)\leq(1-c)\mu(Q_I).
\end{align*}
Thus,
$
\mu(E_{n+1})\leq(1-c)\mu(E_n).
$
Moreover,
\begin{equation}\label{eq:doubling-decay}
\mu(E_n)\leq(1-c)^n\mu(\mathbb D),
\qquad n\geq0.
\end{equation}
Recall
$
L(z)=\log\frac{e}{1-|z|},
$
we have $L(z)\asymp n+1$ for $z\in E_n\setminus E_{n+1}$. Hence, by
\eqref{eq:doubling-decay},
\begin{align*}
\int_{\mathbb D}L(z)^p d\mu(z)
=\sum_{n=0}^{\infty}
\int_{E_n\setminus E_{n+1}}L(z)^p d\mu(z) \lesssim_p\sum_{n=0}^{\infty}(n+1)^p\mu(E_n)
\lesssim_{p,K}\mu(\mathbb D).
\end{align*}
This proves \eqref{eq:doubling-moment}. Now, by \eqref{eq:count}, we have
$
B_\mu(z)\lesssim L(z)$ for all $z\in\mathbb D.$
Since $L(z)\geq1$, it follows from \eqref{eq:doubling-moment}
that
\begin{align*}
\int_{\mathbb D}
\left[L(z)^{p/2}+B_\mu(z)^p\right]d\mu(z)
\lesssim_p\int_{\mathbb D}L(z)^p\,d\mu(z)
\lesssim_{p,K}\mu(\mathbb D).
\end{align*}
By Theorem~\ref{thm:main}, $\mu$ is a
$p$-Bloch-Carleson measure. This completes the whole proof.
\end{proof}

\subsection{Proof of Theorem~\ref{thm:compact}}\label{sec:compact}

\begin{proof}[Proof of Theorem~\ref{thm:compact}]
Suppose that $J_\mu$ is bounded. We shall show that whenever $(f_n)$ lies in the unit
ball of $\B$ and tends to zero uniformly on compact subsets of $\D$, we have
\begin{equation}\label{eq:compactnull}
 \lim_{n\to\infty}\int_{\D}|f_n(z)|^p\dd\mu(z)=0.
\end{equation}
Let $(h_n)$ be any sequence in the unit
ball of $\B$. By Montel's theorem, there is a subsequence $(h_{n_j})$ converges locally uniformly to a
analytic function $h$ on $\D$. Moreover, $\|h\|_{\B}\le1$. Thus
$(h_{n_j}-h)/2$ belongs to the unit ball and tends to zero locally
uniformly. By \eqref{eq:compactnull},
\[
 \lim_{j\to\infty}\int_{\D}|h_{n_j}(z)-h(z)|^p\dd\mu(z)=0.
\]
Thus $h_{n_j}\to h$ in $L^p(\mu)$. This also holds for $0<p<1$. Now, suppose that \eqref{eq:compactnull} fails. Then there is a
$\delta>0$ such that, after passing to a subsequence,
$\int_{\D}|f_n|^p\dd\mu\ge\delta$ for every $n$.
We can therefore choose $0<r_n\uparrow1$ and define $g_n(z)=f_n(r_nz)$ such that
\begin{equation}\label{eq:dilates}
 \|g_n\|_{\B}\le1,\qquad\text{and}\qquad
 \int_{\D}|g_n(z)|^p\dd\mu(z)\ge\frac{\delta}{2}.
\end{equation}
Moreover, for each $n$,
$
 \lim_{|z|\to1}(1-|z|^2)|g_n'(z)|=0.
$

Starting with $n_0=0$ and $s_0=0$, we choose a subsequence
$u_k=g_{n_k}$ and radii $s_k\uparrow1$ inductively. Given $s_{k-1}$,
choose $n_k>n_{k-1}$ so large that $|u_k(0)|\le2^{-k}$ and
$(1-|z|^2)|u_k'(z)|\le2^{-k}$ for $|z|\le s_{k-1}$. With $n_k$ fixed, choose $\max\{s_{k-1},1-2^{-k}\}<s_k<1$ so that
for any $s_k\le |z|<1$,
\[
 (1-|z|^2)|u_k'(z)|\le2^{-k}.
\]
Define an annulus $A_k=\{z\in\D:s_{k-1}<|z|<s_k\}$. Since
$\|u_k\|_{\B}\le1$, we have
\[
 (1-|z|^2)|u_k'(z)|\le\one_{A_k}(z)+2^{-k},\qquad z\in\D.
\]
The annuli $A_k$ are pairwise disjoint. Consequently, at every
$z\in\D$ and for every $m\ge1$,
\[
 (1-|z|^2)\sum_{k=1}^m|u_k'(z)|
 \le\sum_{k=1}^m\one_{A_k}(z)+\sum_{k=1}^m2^{-k}\le2.
\]
Recall $\sum_{k=1}^m|u_k(0)|\le1$, we have for every choose of signs $\varepsilon_k\in\{-1,1\}$
\begin{equation}\label{eq:signed}
 \left\|\sum_{k=1}^m\varepsilon_k u_k\right\|_{\B}\le3
\end{equation}
Now let $\varepsilon_1,\ldots,\varepsilon_m$ be independent
symmetric signs. By Khintchine's inequality, for every $z\in\D$,
\[
 \left(\sum_{k=1}^m|u_k(z)|^2\right)^{p/2}
 \lesssim_p \E\left|\sum_{k=1}^m\varepsilon_k u_k(z)\right|^p.
\]
By Fubini's theorem, \eqref{eq:embedding} and \eqref{eq:signed}, we obtain
\[
 \int_{\D}\left(\sum_{k=1}^m|u_k(z)|^2\right)^{p/2}\dd\mu(z)
 \lesssim_p \E\int_{\D}
       \left|\sum_{k=1}^m\varepsilon_k u_k(z)\right|^p\dd\mu(z)
 \le 3^p C_p(\mu).
\]
The bound is independent of $m$. By monotone convergence,
$
 \int_{\D}\left(\sum_{k=1}^\infty|u_k(z)|^2\right)^{p/2}
 \dd\mu(z)\lesssim_p C_p(\mu)^p<\infty.
$
The integrand dominates every $|u_k|^p$. Since $u_k(z)\to0$ for
each $z\in\D$, by the Dominated Convergence Theorem, we have
$\int_{\D}|u_k|^p\dd\mu\to0$ which contradicts with \eqref{eq:dilates}.
This proves \eqref{eq:compactnull} and completes the proof.
\end{proof}

\section*{Declaration of generative AI use}

AI-based tools are used to assist with mathematical discussions and proof development, the checking of intermediate arguments, literature searches, and the organization and drafting of the exposition. The authors remain fully responsible for all mathematical claims, references, and the final content of the manuscript.


\begin{thebibliography}{BDWZ24}
\bibitem[ARS02]{ARS}
N.~Arcozzi, R.~Rochberg, and E.~Sawyer,
\newblock {Carleson measures for analytic Besov spaces},
\emph{Rev. Mat. Iberoamericana} \textbf{18} (2002), 443--510.

\bibitem[Bao26]{Bao}
G.~Bao,
\newblock {Dirichlet spaces with a class of nonradial weights},
in \emph{Operator Theory}, 2nd ed., D.~Alpay, F.~Colombo, and I.~Sabadini
(eds.), Springer, Cham, 2026, Chapter~74, 2323--2344.

\bibitem[BDWZ24]{BDWZ}
G.~Bao, J.~Du, H.~Wulan, and K.~Zhu,
\newblock {Carleson measures for the Bloch space},
\emph{Studia Math.} \textbf{277} (2024), 99--122.

\bibitem[BGP17]{BGP}
G.~Bao, N.~G.~G\"o\u{g}\"u\c{s}, and S.~Pouliasis,
\newblock {$\mathcal{Q}_p$ spaces and Dirichlet type spaces},
\emph{Canad. Math. Bull.} \textbf{60} (2017), 690--704.

\bibitem[Car58]{Car1} L. Carleson,
\newblock { An interpolation problem for bounded analytic functions}, {\sl Amer. J. Math.}, {\bf 80} (1958), 921-930.

\bibitem[Car62]{Car2} L. Carleson,
\newblock {Interpolation by bounded analytic functions and the Corona problem},
{\sl Ann. of Math.} {\bf 76} (1962), 547-559.


\bibitem[DLP26]{DLP}
A.~Dayan, A.~Llinares and K.-M.~Perfekt,
\newblock Restrictions of B\'ekoll\'e-Bonami weights and Bloch functions,
\emph{Studia Math.} \textbf{288} (2026), 233--254.

\bibitem[DRWW23]{DRWW}
Y. Duan, J.  R\"atty\"a, S. Wang, and F. Wu,
\newblock { Two weight inequality for Hankel form
on weighted Bergman spaces induced by doubling weights},
{\sl Adv. Math.} \text{ 431} (2023), Paper No. 109249, 47 pp.


\bibitem[GJ82]{GJ}
J.~B.~Garnett and P.~W.~Jones,
\newblock BMO from dyadic BMO,
\emph{Pacific J. Math.} \textbf{99} (1982), 351--371.

\bibitem[GPPR08]{GPPR}
D.~Girela, J.~\'A.~Pel\'aez, F.~P\'erez-Gonz\'alez, and J.~R\"atty\"a,
\newblock {Carleson measures for the Bloch space},
\newblock \emph{Integral Equations Operator Theory} \textbf{61} (2008), 511--547.

\bibitem[HZ26]{HZ}
B.~Hu and X.~Zhou,
\newblock The $p$--Bloch--Carleson measure problem for $0<p<\infty$:
 A complete characterization via Carleson tents,
\newblock preprint (2026), {arXiv:2606.16760v3}.

\bibitem[Mak90]{Mak}
N.~G.~Makarov,
\newblock Probability methods in the theory of conformal mappings,
\emph{Leningrad Math. J.} \textbf{1} (1990), 1-56.

\bibitem[NS20]{NS}
A.~Nicolau and O.~Soler i Gibert,
\newblock {Approximation in the Zygmund class},
\emph{J. Lond. Math. Soc.} (2) \textbf{101} (2020), 226-246.


\bibitem[YY24]{YY} W.  Yang and C. Yuan,
\newblock { Analytic function spaces associated with the $p$-Carleson measure for the Bloch space},
{\sl  Complex Anal. Oper. Theory} \textbf{ 18} (2024),  Paper No. 69, 24 pp.

\bibitem[Zhu07]{Zhu} K. Zhu,
{\sl Operator Theory in Function Spaces}, American Mathematical Society,
Providence, RI, 2007.


\end{thebibliography}
\end{document}